\documentclass{amsart}
\usepackage{amssymb}
\usepackage{tikz-cd}

\newcommand{\aFin}{\aF}
\newcommand{\tEFin}{\widetilde{E\aFin}}
\newcommand{\tEFinE}{\tEFin_{\!\oE}}
\newcommand{\tET}{\widetilde{E\bT}}
\newcommand{\GEinfty}{$G$-$E_{\infty}$}
\newcommand{\TEinfty}{$\bT$-$E_{\infty}$}

\newcommand{\aPull}{\mathrm{P}}

\newcommand{\overto}[1]{\xrightarrow{\,#1\,}}
\newcommand{\overfrom}[1]{\xleftarrow{\,#1\,}}

\let\Lim\lim
\def\lim{\Lim\nolimits}

\mathchardef\varDelta="7101

\let\iso\cong
\let\sma\wedge

\renewcommand{\to}{\mathchoice{\longrightarrow}{\rightarrow}{\rightarrow}{\rightarrow}}
\newcommand{\from}{\mathchoice{\longleftarrow}{\leftarrow}{\leftarrow}{\leftarrow}}

\DeclareMathAlphabet{\catsymbfont}{U}{rsfs}{m}{n}

\newcommand{\aF}{{\catsymbfont{F}}}

\newcommand{\aP}{{\catsymbfont{P}}}

\newcommand{\oC}{{\mathcal{C}}}
\newcommand{\oE}{{\mathcal{E}}}
\newcommand{\oL}{{\mathcal{L}}}

\newcommand{\oO}{{\mathcal{O}}}
\newcommand{\oCom}{\oC\!\mathit{om}}

\newcommand{\bL}{{\mathbb{L}}}

\newcommand{\bS}{{\mathbb{S}}}
\newcommand{\bP}{{\mathbb{P}}}

\newcommand{\bR}{{\mathbb{R}}}
\newcommand{\bT}{{\mathbb{T}}}

\def\quickop#1{\expandafter\DeclareMathOperator\csname
#1\endcsname{#1}}
\quickop{id}\quickop{Id}\quickop{holim}\quickop{hocolim}\quickop{op}
\quickop{co}\quickop{Ar}\quickop{sing}\quickop{Hom}\quickop{w}\quickop{Ho}
\quickop{ob}\quickop{diag}\quickop{Cyc}\quickop{Fib}\quickop{Cof}
\quickop{tr}\quickop{trc}\quickop{Gal}\quickop{colim}\quickop{triv}
\quickop{red}\quickop{hoeq}\quickop{inc}\quickop{cyc}
\quickop{fin}\quickop{cy}\quickop{Fix}\quickop{Tot}\quickop{res}\quickop{Sp}
\quickop{Span}\quickop{Gpd}\quickop{Cat}\quickop{Fin}\quickop{Mod}\quickop{CAlg}
\quickop{Vect}\quickop{Fun}\quickop{can}
\quickop{Tr}\quickop{Ad}
\quickop{Aut}\quickop{Map}

\numberwithin{equation}{section}
\newtheorem{thm}[equation]{Theorem}
\newtheorem*{thm*}{Theorem}

\newtheorem{prop}[equation]{Proposition}

\theoremstyle{definition}

\newtheorem{rem}[equation]{Remark}

\newcommand{\term}[1]{\textit{#1}}

\begin{document}

\title[Fracturing circle equivariant $N_{\infty}$ ring spectra]
{Fracturing circle equivariant $N_{\infty}$ ring spectra 
by geometric fixed points}

\author{Andrew J. Blumberg}
\address{Department of Mathematics, Columbia University, 
New York, NY \ 10027}
\email{blumberg@math.columbia.edu}
\thanks{The first author was supported in part by NSF grant
DMS-2405029}
\author{Michael A. Mandell}
\address{Department of Mathematics, Indiana University,
Bloomington, IN \ 47405}
\email{mmandell@iu.edu}
\thanks{The second author was supported in part by NSF grant
DMS-2405030}

\ifx\draftdate\undefined\else\date{\draftdate}\fi
\subjclass[2020]{Primary 55P43, 55P91}

\begin{abstract}
We show that for the circle group $\mathbb{T}$,
$N_{\infty}$ ring spectra decompose 
multiplicatively (with norms) in terms of the geometric $\mathbb{T}$-fixed points and
the completion at the family of proper (i.e., finite) subgroups.
This is a new phenomenon that does not have an analogue for finite
groups. 
\end{abstract}

\maketitle

\section{Introduction}

Elmendorf's theorem~\cite{Elmendorf-Systems}
is a foundational result in modern equivariant homotopy theory
that establishes an equivalence between the
homotopy theory of $G$-spaces and the homotopy theory of diagrams of
fixed points.  This result allows us to decompose complicated
equivariant questions and constructions into simpler pieces, and has
become a central aspect of the modern approach to the subject.

Elmendorf's theorem was anticipated by the observation that weak
equivalences of $G$-spaces defined as maps that induce weak
equivalences on passage to fixed point spaces for all closed subgroups $H
\leq G$ satisfy a version of the Whitehead theorem.  Although the
stable situation is more complicated, Elmendorf's theorem admits a
satisfying generalization, at least for finite groups, in terms of the
spectral Mackey functors of Barwick~\cite{Barwick-Mackey} or the
spectral presheaves of
Guillou--May~\cite{GuillouMay-Presheaves}. These theories 
describe the equivariant stable category in terms of spectral
diagrams of categorical fixed point spectra.

In the stable setting, the categorical fixed point functors $(-)^{H}$
detect weak equivalences and are the direct generalization of fixed
points of spaces in terms of their mapping properties.  They do not
commute with the suspension spectrum functor, but we have another
collection that does, called the geometric fixed point functors
$\Phi^H$.  The geometric fixed point functors also detect weak
equivalences~\cite[XVI.6.4]{May-Alaska}, \cite[VI.1.5]{BM-cycl23}, but
because there is not an obvious diagrammatic structure on the
collection of geometric fixed points, the analogous question of
decomposing the $G$-stable category in terms of this kind of data is
more complex. The key insight (retroactively clear in work of
Greenlees--May~\cite{GreenleesMay-Tate}) is that instead of a diagram,
the structure requires maps to Tate fixed point and related spectra.
Abram--Kriz~\cite{AbramKriz-Cobordism},
Glasman~\cite{Glasman-Stratified} and
Nikolaus--Scholze~\cite{NikolausScholze} all implicitly or explicitly
construct models for the genuine $G$-equivariant stable category as an
$(\infty,1)$-category along these lines for $G$ a finite cyclic group
(or more generally).  An essential part of the
Nikolaus--Scholze work~[\textit{op.\ cit.}] on $TC$ is that the
structures for all finite cyclic groups paste together in the presence
of an action of the circle group $\bT$.  Their theory can be
interpreted to construct a geometric fixed point based model of
localized genuine $\bT$-equivariant homotopy theory for the family
$\aFin$ of finite subgroups of $\bT$.

We can reconstitute a genuine $\bT$-spectrum $X$ from its
\term{$\aFin$-colocal} $\bT$-spectrum $X\sma E\aFin_{+}$, or better, its
\term{$\aFin$-complete} $\bT$-spectrum
\[
X^{E\aFin}\simeq (X\sma E\aFin_{+})^{E\aFin},
\]
together with its geometric $\bT$-fixed points $\Phi^{\bT}X$ and the
patching data of a map
\[
\Phi^{\bT}X
\to \Phi^{\bT}(X^{E\aFin})=T^{\bT}_{\aFin}(X).
\]
The latter spectrum $T^{\bT}_{\aFin}(X)$ is a version of the Tate fixed
point spectrum, called the $\aFin$-Tate fixed point spectrum.  Intuitively, it
throws away all finite fixed point information in the way Tate throws
away all free information.  This reconstruction is coherent enough
that it admits an $(\infty,1)$-categorical interpretation: the
$(\infty,1)$-category of genuine $\bT$-spectra is
equivalent to the $(\infty,1)$-category of diagrams consisting of a
non-equivariant spectrum $Z$, an $\aFin$-complete $\bT$-spectrum $Y$, and a
comparison map from $Z$ to the $\aFin$-Tate fixed point spectrum of
$Y$.  The following theorem is well-known to those working in this area
and follows, for example,
from the work of
Ayala--Mazel-Gee--Rozenblyum~\cite[\S6.1]{AyalaMazelGeeRozenblyum-Stratified},
which studies the general case of reconstituting genuine
$G$-equivariant homotopy theory from geometric fixed point data for
$G$ a compact Lie group.

\begin{thm}\label{main:add}
Let $\Sp^{\bT}$ denote the $(\infty,1)$-category of genuine
$\bT$-spectra, $\Sp^{\bT}_{\aF}$ its localization for the family
$\aFin$ of finite subgroups, and $\Sp$ the $(\infty,1)$-category of
non-equivariant spectra.  Then $\Sp^{\bT}$ is 
equivalent to the comma $(\infty,1)$-category 
\[
\bigl(\ \Id_{\Sp} \ \downarrow\  T^{\bT}_{\aFin}\ \bigr)
\]
for the identity functor on $\Sp$ over the $\aFin$-Tate fixed point
functor 
\[
T^{\bT}_{\aFin}\colon \Sp^{\bT}_{\aF}\to \Sp, \qquad 
T^{\bT}_{\aFin}(Y):=\Phi^{\bT}(Y^{E\aFin})
\]
by the functor sending $X$ in $\Sp^{\bT}$ to
$\Sp^{\bT}_{\aFin}$ by localization and to $\Sp$ by geometric fixed
points $\Phi^{\bT}$ with gluing data the map $\Phi^{\bT}(X)\to
\Phi^{\bT}(X^{E\aFin})$ induced by the $\aFin$-completion map $X\to
X^{E\aFin}$. 
\end{thm}

The theorem asserts that the genuine $\bT$-equivariant stable category is
equivalent to an appropriate homotopy category of diagrams of the form 
\[
(Z,Y,Z\to T^{\bT}_{\aFin}(Y))
\]
where $Z$ is a non-equivariant spectrum, $Y$ is an
$\aF$-complete $\bT$-spectrum, and $Z\to T^{\bT}_{\aFin}(Y)$ is a map
of non-equivariant spectra. 

The purpose of this paper is to prove the corresponding result in the
multiplicative setting for $N_{\infty}$ ring spectra.  For an
$N_{\infty}$ $\bT$-operad $\oE$, let $\Sp^{\bT}[\oE]$ denote the
$(\infty,1)$-category of $\oE$-algebras in orthogonal $\bT$-spectra
localized at the weak equivalences and let $\Sp^{\bT}_{\aFin}[\oE]$
denote this $(\infty,1)$-category localized at the
$\aFin$-equivalences; then $\Sp^{\bT}_{\aFin}[\oE]$ is also equivalent
to the full subcategory of $\Sp^{\bT}[\oE]$ consisting of the
$\aFin$-complete objects (the objects $X$ for which the canonical
map $X\to X^{E\aFin}$ is a weak equivalence).  Because $\oE$ is
$N_{\infty}$, its fixed points $\oE^{\bT}$ form an $E_{\infty}$
(non-equivariant) operad, and we write $\Sp[\oE^{\bT}]$ for the
$(\infty,1)$-category of $\oE^{\bT}$-algebras in orthogonal spectra.
The following is the main theorem.

\begin{thm}\label{main:mult}
Let $\oE$ be an $N_{\infty}$ $\bT$-operad.  
Then $\Sp^{\bT}[\oE]$ is 
equivalent to the comma $(\infty,1)$-category 
\[
\bigl(\ \Id_{\Sp[\oE^{\bT}]} \ \downarrow\  T^{\bT}_{\aFin}\ \bigr)
\]
for the identity functor on $\Sp[\oE^{\bT}]$ over the $\aFin$-Tate
fixed point functor
\[
T^{\bT}_{\aFin}\colon \Sp^{\bT}_{\aF}[\oE]\to \Sp[\oE^{\bT}], \qquad 
T^{\bT}_{\aFin}(Y):=\Phi^{\bT}(Y^{E\aFin})
\]
by the functor sending $X$ in $\Sp^{\bT}[\oE]$ to
$\Sp^{\bT}_{\aFin}[\oE]$ by localization and to $\Sp[\oE^{\bT}]$ by
geometric fixed points
$\Phi^{\bT}$ with gluing data the map $\Phi^{\bT}(X)\to
\Phi^{\bT}(X^{E\aFin})$ induced by the $\aFin$-completion map $X\to 
X^{E\aFin}$.
\end{thm}

In parallel to Theorem~\ref{main:add}, Theorem~\ref{main:mult}
asserts that the homotopy category of $\Sp^{\bT}[\oE]$
is equivalent to an appropriate homotopy category of diagrams of the form 
\[
(Z,Y,Z\to T^{\bT}_{\aFin}(Y))
\]
where $Z$ is an $\oE^{\bT}$-algebra in non-equivariant spectra, $Y$
is an $\aF$-complete $\oE$-algebra in genuine $\bT$-spectra, and $Z\to
T^{\bT}_{\aFin}(Y)$ is a map of $\oE^{\bT}$-algebras in
non-equivariant spectra.

When $\oE$ is $E_{\infty}$ (meaning that it has the minimal transfer
system), the previous theorem is a straightforward consequence
of the additive case of Theorem~\ref{main:add} and the symmetric
monoidal structure constructed for example 
in~\cite[\S6.1]{AyalaMazelGeeRozenblyum-Stratified}.  When 
$\oE$ has a non-trivial transfer system, a model for
$\Sp^{\bT}_{\aF}[\oE]$ in terms of the geometric fixed point
stratification does not appear to be in the literature; however, we
expect $\Sp^{\bT}_{\aF}[\oE]$ admits a model as in the work of Li--Pan~\cite{LiPan-Normed}
generalizing the model in Yang~\cite{Yang-Normed} for the group $C_p$.

The previous theorem has no analogue for finite groups when $\oE$ is a
\GEinfty\ operad (has the complete transfer system).  For a finite
group $G$, the analogue of $\aFin$ is the family $\aP$ of proper
subgroups.  We have the $\aP$-Tate fixed point functor
$T^{G}_{\aP}(X)=\Phi^{G}(X^{E\aP})$, and we can look at the comma category 
\[
\bigl(\ \Id_{\Sp[\oE^{G}]} \ \downarrow\  T^{G}_{\aP}\ \bigr).
\]
In the case when $G=C_{p}$ (the cyclic group of prime order $p$), the
functor $T^{G}_{\aP}$ is the usual Tate fixed point functor $T^{G}$.  Work
of McClure~\cite[Theorem~2]{McClure-EinftyTate} on Tate spectra shows
directly for $G=C_{p}$ that there is no object of $\Sp^{G}[\oE]$ that
corresponds to the object of the comma category with $*$ in
$\Sp^{G}_{\aP}[\oE]$ and $\bS$ (or any non-trivial object) in
$\Sp[\oE^{G}]$.  This failure generalizes to any (non-trivial) finite
group $G$ with
essentially the same argument.  We discuss this 
more in the context of Theorem~\ref{thm:tds} below.  Replacing $\aFin$
with the family $\aP$ of proper closed subgroups, the theorem does
generalize to all connected compact Lie groups, with the same
argument.  As a concrete model for $\Sp^{G}_{\aP}[\oE]$ in terms of
geometric fixed points currently seems entirely out of reach when $G$
has dimension $2$ or more, we leave the details of this generalization to
the interested reader. 

The proof of Theorem~\ref{main:mult} uses the following
theorem, which is due to
Hill--Hopkins~\cite[8.5]{HillHopkins-EqSymMon}; we prove it in
Section~\ref{sec:tds} using 
the theory underlying the new 
multiplicative tom Dieck splitting of~\cite[1.4]{BM-push}.  The
theorem concerns the cofamily universal space $\tEFin$ obtained as the
based homotopy cofiber of the based map $E\aFin_{+}\to S^{0}$
collapsing $E\aFin$ to the non-base point.  We denote the genuine
suspension spectrum of $\tEFin$ as $\Sigma^{\infty}\tEFin$.  We say that an
orthogonal $\bT$-spectrum $X$ is \term{a model for $\Sigma^{\infty}\tEFin$}
if it is weakly equivalent to $\Sigma^{\infty}\tEFin$; equivalently,
$X$ is a model for $\Sigma^{\infty}\tEFin$ if and only if
$\Phi^{C}X\simeq *$ for all finite subgroups $C\leq \bT$ and
$\Phi^{\bT}X\simeq \bS$. 

\begin{thm}[{\cite[8.5]{HillHopkins-EqSymMon}}]\label{thm:tds}
There exists a model for $\Sigma^{\infty}\tEFin$ with the structure of
an algebra over the linear isometries operad for a complete
$\bT$-universe. 
\end{thm}

The linear isometries operad for a complete
$\bT$-universe is \TEinfty\ (has the complete transfer system), and so
taking the cartesian product with 
any $N_{\infty}$ operad $\oE$ and using change of operads, we get a
model for $\Sigma^{\infty}\tEFin$ with the structure of an
$\oE$-algebra.  Once we know a multiplicative model for
$\Sigma^{\infty}\tEFin$ exists, it is essentially unique by the usual
trick:  If $X$ and $Y$ are models for $\Sigma^{\infty}\tEFin$ which
are $\oE$-algebras, we get weak equivalences 
\[
X\iso X\sma \bS\overto{\simeq} X\sma Y \overfrom{\simeq} \bS \sma Y\iso Y
\]
when $\oE(0)=*$ (that is, when $\bS$ is the initial $\oE$-algebra). In the
general case when $\oE(0)$ is just contractible but not the one-point
space, we get the slightly longer zigzag
\[
X\iso X\sma \bS\overfrom{\simeq} X\sma (\bS\sma \oE(0)_{+})
\overto{\simeq} X\sma Y \overfrom{\simeq} 
(\bS\sma \oE(0)_{+})\sma Y\overto{\simeq}\bS \sma Y\iso Y
\]
using the initial $\oE$-algebra $\bS\sma \oE(0)_{+}$ and the
$\oE$-algebra weak equivalence $\bS\sma \oE(0)_{+}\to \bS$.

The existence of a \TEinfty\ model for $\Sigma^{\infty}\tEFin$ is
surprising in light of McClure's work~\cite{McClure-EinftyTate} on
multiplicative structures on Tate fixed point spectra.  For $G=C_{p}$,
the family 
of proper subgroups consists of just the trivial subgroup: its
universal space is the free contractible $G$-space $EG$, and the
spectrum $\Sigma^{\infty}\widetilde{EG}$ 
is famously \emph{not} \GEinfty\ by~\cite{McClure-EinftyTate}. This
is a general phenomenon related to the fact that the underlying
non-equivariant spectrum of $\Sigma^{\infty}\widetilde{EG}$ is weakly
contractible (weakly equivalent to $*$).  Let $G$ be any finite group,
let $\oE$ be an $N_{\infty}$ $G$-operad that has $G$ as an admissible
$G$-set (for example, a \GEinfty\ operad), and let $A$ be an
$\oE$-algebra in orthogonal $G$-spectra whose underlying
non-equivariant spectrum is weakly 
contractible; then $A$ is itself weakly contractible. This is because
the hypothesis on $\oE$ gives $A$ a norm multiplication
\[
N_{e}^{G}A\to A,
\]
which on the underlying non-equivariant spectra is a map of
$E_{\infty}$ ring spectra.  Because the (derived) norm $N_{e}^{G}A$
depends only on the underlying non-equivariant spectrum of $A$, and
the derived norm $N_{e}^{G}$ of $*$ is weakly contractible, it follows
that $N_{e}^{G}A$ is weakly contractible. 
Since the map $N_{e}^{G}A\to A$ is in
particular unital, the identity element of $\pi_{0}^{G} A$ is the same as
the zero element, forcing $A$ to be weakly contractible.  This
does not happen for $G=\bT$. In this case, if $R$ is a weakly
contractible (non-equivariant) $E_{\infty}$ ring spectrum, the
derived norm $N_{e}^{\bT}R$ is not weakly contractible but in fact
is a model for $\Sigma^{\infty}\tEFin$; see~\cite[2.6]{BHM-Norms} or
Section~\ref{sec:tds}.  This phenomenon is one of the artifacts of the
current foundations of multiplicative equivariant homotopy theory for
compact Lie groups that suggests the existence of a richer structure,
as explained in~\cite[\S5]{BM-push}.

\subsection*{Outline}Section~\ref{sec:tds} proves
Theorem~\ref{thm:tds} by constructing the relevant structure.
Section~\ref{sec:pfmain} then proves Theorem~\ref{main:mult} using
Theorem~\ref{thm:tds}, the results of~\cite{BM-push}, and standard
results on the equivariant homotopy theory of spectra ``concentrated
over $N$''~\cite[II\S9]{LMS}.

\subsection*{Acknowledgments}
We would like to thank Mike Hill and Mike Hopkins for many years of
illuminating discussion about multiplicative phenomena in equivariant
stable homotopy theory.  We also thank John Greenlees for helpful
correspondence.

\section{Proof of Theorem~\ref{thm:tds}}\label{sec:tds}

Let $\oL$ denote the linear isometries operad on a complete
$\bT$-universe.  We prove Theorem~\ref{thm:tds} by constructing an
$\oL$-algebra model for $\Sigma^{\infty}\tEFin$.  In
fact, we give three variants for extra utility in future work.

For the first construction, we use the observation above that the
(derived) norm $N_{e}^{\bT}$ on a weakly contractible non-equivariant
$E_{\infty}$ ring spectrum should be a \TEinfty\ model for $\Sigma^{\infty}\tEFin$.
Here we work on the point-set level in equivariant and non-equivariant
orthogonal spectra, taking advantage of the fact that the model
category of commutative ring orthogonal $\bT$-spectra is Quillen
equivalent to the model category of $\oL$-algebras in orthogonal
$\bT$-spectra, and constructing a commutative ring orthogonal $\bT$-spectrum
model of $\Sigma^{\infty}\tEFin$ in particular constructs an
$\oL$-algebra model.  We use $\bP_{\bT}$ and
$\bP$ to denote the free commutative ring functors in the
equivariant and non-equivariant settings, respectively.  Writing
$S^{0}_{c}$ for a positive cofibrant model of $\bS$, we get a
cofibrant approximation of $*$ as a commutative ring orthogonal
spectrum as the pushout
\[
P=\bS\sma_{\bP(S^{0}_{c}\sma \partial I_{+})}\bP(S^{0}_{c}\sma I_{+})
\]
where the map
\[
\bP(S^{0}_{c}\sma \partial I_{+})\to \bS
\]
is induced by a map
\[
S^{0}_{c}\sma \partial I_{+}\to \bS
\]
that picks out the zero and unit elements of $\pi_{0}\bS$, and the map
\[
\bP(S^{0}_{c}\sma \partial I_{+})\to \bP(S^{0}_{c}\sma I_{+})
\]
is induced by the inclusion of $\partial I=\{0,1\}$ in $I=[0,1]$.
By~\cite[1.1--1.2]{ABGHLM}, we have that the norm $N_{e}^{\bT}P$ is
given by
\[
A:=N_{e}^{\bT}P\iso \bS\sma_{\bP_{\bT}(\bT_{+}\sma S^{0}_{c}\sma \partial
I_{+})} \bP_{\bT}(\bT_{+}\sma S^{0}_{c}\sma I_{+}).
\]
To see that $A$ is a commutative ring orthogonal $\bT$-spectrum model
for $\Sigma^{\infty}\tEFin$, we check its (derived) geometric fixed
points.  First 
note that $A$ is non-equivariantly weakly contractible since in
$\pi_{0}A$, we have $0=1$.  Because $A$ has a cyclotomic
structure~\cite[1.5]{ABGHLM}, for any finite subgroup $C$ of $\bT$, we
have a non-equivariant weak equivalence $A\simeq \Phi^{C}A$, and this
shows that all of these geometric fixed points are non-equivariantly
weakly contractible.  To calculate the geometric $\bT$-fixed points,
we note that the usual filtration on $\bP X$ by powers of $X$ induces a
filtration on $A$ by Hurewicz cofibrations (see, for
example, \cite[(5.6.3)]{Mandell-Operads} and the proof of
Lemma~8.7.(i) in~\cite[p.~3227]{ChadwickMandell}).  The associated
graded orthogonal $\bT$-spectrum in degree $n>0$ is 
\[
Gr^{n} A\iso (\bT_{+}\sma S^{0}_{c}\sma S^{1})^{(n)}/\Sigma_{n}
\]
and $Gr^{0}A$ is isomorphic to $\bS$ via the inclusion of the unit in
$A$.  Using 
$F_{\bR}S^{1}$ as a model for $S^{0}_{c}$, the computation
of~\cite[(3.3)]{BM-push} (or the proof of~\cite[2.6]{BHM-Norms})
generalizes to show 
\[
\Phi^{\bT}((\bT_{+}\sma S^{0}_{c}\sma S^{1})^{(n)}/\Sigma_{n})=*
\]
for $n>0$; in other words, $\Phi^{\bT}Gr^{n}A=*$ for $n>0$. The
inclusion of the unit $\bS\to A$ therefore induces an isomorphism 
$\bS \to \Phi^{\bT}A$.  This shows that $A$ is a
commutative ring orthogonal $\bT$-spectrum model for
$\Sigma^{\infty}\tEFin$.  The (unique) map of operads to the final
operad $\oCom$ 
then endows $A$ with the structure of an algebra over the linear
isometries operad on a complete $\bT$-universe.  We can get a
cofibrant model for $\Sigma^{\infty}\tEFin$ as an $\oL$-algebra using
the pushout of $\oL$-algebras (which we write here as $\star$ following
\cite[XIII.1.8]{EKMM}) and the
free $\oL$-algebra functor (which we write here as $\bL_{\bT}$) in place
of the smash product and free commutative ring orthogonal spectrum
functor: 
\[
\bS\star_{\bL_{\bT}(\bT_{+}\sma S^{0}_{c}\sma \partial
I_{+})} \bL_{\bT}(\bT_{+}\sma S^{0}_{c}\sma I_{+}).
\]

For the second construction, we start with $\tET$, the based homotopy
cofiber of the based map $E\bT_{+}\to
S^{0}$. McClure~\cite[Lemma~3]{McClure-EinftyTate} shows that $\tET$
has an essentially unique structure of an $E_{\infty}$ smash monoid in
based $\bT$-spaces, giving $\Sigma^{\infty}\tET$ the 
structure of an $E_{\infty}$ ring spectrum.  Since $\oL$ is a
\TEinfty\ operad, its fixed point operad $\oL^{\bT}$
is a non-equivariant $E_{\infty}$ operad.  Let
$j\colon \oL^{\bT}\to \oL$ be the inclusion, a map of
$\bT$-operads. Using change of $E_{\infty}$
operads if necessary gives a model $X$ for $\Sigma^{\infty}\tET$ that is an
algebra over $\oL^{\bT}$. Alternatively, \cite[\S3]{BM-tthh} gives a
direct construction of a model of $\Sigma^{\infty}\tET$ as an
$\oL^{\bT}$-algebra. (Using the formula there, this construction becomes a
variant of the first construction.)  Taking the (derived) pushforward
along $j$, we get an $\oL$-algebra $B:=j_{*}X$.  To see that $B$ is an 
$\oL$-algebra model for $\Sigma^{\infty}\tEFin$, we calculate its
geometric fixed points using the multiplicative tom Dieck splitting
formula of~\cite[1.2,1.4]{BM-push}.  For $C<\bT$ a finite subgroup,
the splitting formula for $\Phi^{C}B$ includes a term $X\otimes_{C}EC$
for the trivial subgroup $e\leq C$; since $X$ is non-equivariantly
weakly contractible and we have a non-equivariant
map of $E_{\infty}$ ring spectra from $X$ to $X\otimes_{C}EC$, it
follows that $X\otimes_{C}EC$ is also
non-equivariantly weakly contractible.  Since the coproduct of
$E_{\infty}$ ring spectra is equivalent to the smash product, the
trivial smash factor $X\otimes_{C}EC$ makes the entire coproduct
comprising $\Phi^{C}B$ non-equivariantly weakly contractible.
For the whole group $\bT$, the splitting formula for $\Phi^{\bT}B$ has
only a single factor, $\Phi^{\bT}X\simeq \bS$.  This shows that $B$ is
a model for $\Sigma^\infty \tEFin$.

The third construction is a variant of the second where we start with
$\tEFin$ instead of $\tET$.  Essentially the same argument of 
McClure~\cite[\S2]{McClure-EinftyTate} shows that $\tEFin$ admits the
structure of an $E_{\infty}$ smash monoid in based $\bT$-spaces, and the
argument proceeds as in the paragraph above.  This variant is the only
one of the three that generalizes to connected compact Lie groups of
dimension bigger than $1$ to construct an $\oL$-algebra model of
$\Sigma^{\infty}\widetilde{E\aP}$ for the family
$\aP$ of proper closed subgroups. 

In the third construction, we can give a concrete model of the based
$\bT$-space $\tEFin$ as an $\oL^{\bT}$-algebra for the smash product of
based $\bT$-spaces as follows.  Let $U$ be the
complete $\bT$-universe used to construct $\oL$. Let $V$ be the
orthogonal complement of the fixed point subspace
$U^{\bT}$ in $U$. Then $S^{V}$ topologized as the
colimit of $S^{W}$ where $W<V$ ranges over the finite dimensional
$\bT$-stable vector subspaces gives a model for $\tEFin$.  Moreover,
$(S^{V})^{(n)}\iso S^{V^{n}}$ and using orthogonal complements, this
model has a canonical action of $\oL^{\bT}$ via the tautological
action of $\oL^{\bT}$ on $U$.

\section{Proof of Theorem~\ref{main:mult}}\label{sec:pfmain}

In this section, we prove Theorem~\ref{main:mult}.  We fix an
$N_{\infty}$ $\bT$-operad $\oE$; for convenience, we assume without
loss of generality that $\oE(0)=*$, so $\bS$ is the initial
$\oE$-algebra.  

As a consequence of Theorem~\ref{thm:tds}, we have a
model for $\Sigma^{\infty}\tEFin$ as an $\oE$-algebra, which we denote
as $\tEFinE$.  For any $\oE$-algebra $X$, we then get the diagram 
\begin{equation}\label{eq:isodiag}
\begin{tikzcd}
X \arrow[r] \arrow[d,"c"'] & X\sma \tEFinE \arrow[d,"c\sma \id"] \\
X^{E\aFin} \arrow[r] & X^{E\aFin}\sma \tEFinE
\end{tikzcd}
\end{equation}
in the $(\infty,1)$-category $\Sp^{\bT}[\oE]$, natural in $X$, where the
vertical maps are induced by the map $E\aFin\to *$, and the
horizontal maps induced by the initial map $\bS\to \tEFinE$.
Following~\cite[\S17]{GreenleesMay-Tate}, we use the notation
\[
\tau_{\aFin}X:=X^{E\aFin}\sma \tEFinE.
\]
As observed there, the diagram is homotopy cartesian.

\begin{prop}\label{prop:isosep}
Diagram~\eqref{eq:isodiag} is cartesian in the $(\infty,1)$-category
$\Sp^{\bT}[\oE]$. 
\end{prop}

\begin{proof}
The underlying diagram in $\Sp^{\bT}$ is the isotropy separation
diagram for $\bT$; it is cartesian because the homotopy fiber
on top is $X\sma E\aFin_{+}$, the homotopy fiber 
on the bottom is $X^{E\aFin}\sma E\aFin_{+}$, and
the map is induced by the map $X\to X^{E\aFin}$, which becomes an
isomorphism in the $(\infty,1)$-category $\Sp^{\bT}$ after smashing
with $E\aFin_{+}$. 
\end{proof}

The previous proposition allows reassembly from pieces, and we can
identify the pieces in terms of the category of $\oE$-algebras
``concentrated over $\bT$''.  Following~\cite[II\S9]{LMS} (see the
paragraph following Proposition~9.3), we say that a
$\bT$-spectrum $X$ is \term{concentrated over $\bT$}, when
$\pi^{C}_{*}X=0$ for $C\lneqq \bT$.  The following are clearly
equivalent: 
\begin{enumerate}
\item $X$ is concentrated over $\bT$.
\item The underlying $C$-spectrum of $X$ is weakly contractible
(isomorphic to $*$ in  the $(\infty,1)$-category $\Sp^{C}$ of genuine
$C$-spectra) for  all $C\in \aFin$.
\item The (derived) geometric fixed point spectrum $\Phi^{C}X$ is weakly
contractible as a non-equivariant spectrum (isomorphic to $*$ in the
$(\infty,1)$-category $\Sp$ of non-equivariant spectra) for all
$C\in \aFin$. 
\item The map $X\to X\sma \tEFin$ is a weak equivalence (an
isomorphism in the $(\infty,1)$-category $\Sp^{\bT}$).
\end{enumerate}
We denote the full subcategory of the $(\infty,1)$-category
$\Sp^{\bT}$ consisting of the $\bT$-spectra concentrated over $\bT$ as
$\Sp^{\bT}/\bT$.  Likewise, for any $\bT$-operad $\oO$, we write
$\Sp^{\bT}[\oO]/\bT$ for the full subcategory of the
$(\infty,1)$-category $\Sp^{\bT}[\oO]$ consisting of the
$\oO$-algebras whose underlying orthogonal $\bT$-spectra are
concentrated over $\bT$.  Using the natural transformation $\Id\to
(-)\sma \tEFinE$ in $\Sp^{\bT}[\oE]$ induced by the initial map
$\bS\to \tEFinE$, we get the following proposition as an immediate
consequence of the last point above.

\begin{prop}\label{prop:adj}
The inclusion of $\Sp^{\bT}[\oE]/\bT$ in $\Sp^{\bT}[\oE]$ is
reflective with left adjoint given by $(-)\sma \tEFinE$.
\end{prop}

By the corresponding result in $\bT$-spectra, we have that
$X^{E\aFin}\simeq *$ for any $X$ in $\Sp^{\bT}/\bT$ or
$\Sp^{\bT}[\oE]/\bT$.  We then get the following theorem.

\begin{thm}\label{thm:concvers}
Let 
\[
\aPull=
(\ \Id_{\Sp^{\bT}[\oE]/\bT}\ \downarrow\ \tau_{\aFin}\ )
\]
be the comma $(\infty,1)$-category 
for the identity functor on $\Sp^{\bT}[\oE]/\bT$ over the functor
\[
\tau_{\aFin}\colon \Sp^{\bT}_{\aFin}[\oE] \to \Sp^{\bT}[\oE]/\bT,
\qquad Y\mapsto Y^{E\aFin}\sma \tEFinE.
\]
Then the functor $\Sp^{\bT}[\oE]\to \aPull$ taking an object $X$ to the object 
\[
X\sma \tEFinE\in \Sp^{\bT}[\oE]/\bT,\quad 
X\in \Sp^{\bT}_{\aFin}[\oE],\quad 
c\sma \id\colon X\sma \tEFinE\to X^{E\aFin}\sma \tEFinE
\]
(with $c\sma \id$ as in~\eqref{eq:isodiag}) is an  
equivalence.
\end{thm}

\begin{proof}
Using the inclusion of $\Sp^{\bT}_{\aF}[\oE]$ in $\Sp^{\bT}[\oE]$ as
the $\aFin$-complete objects (i.e., $Y\mapsto Y^{E\aFin}$) and the standard
inclusion of $\Sp^{\bT}[\oE]/\bT$ in $\Sp^{\bT}[\oE]$, an object
\[
(A,B,A\to B^{E\aFin}\sma \tEFinE)
\]
in $\aPull$ gives a hinge
\[
B^{E\aFin}\to B^{E\aFin}\sma \tEFinE\from A
\]
in $\Sp^{\bT}[\oE]$.  Taking the pullback gives a functor $\aPull\to
\Sp^{\bT}[\oE]$.  The composite on $\Sp^{\bT}[\oE]$ is naturally
isomorphic to the identity because~\eqref{eq:isodiag} is cartesian.
The composite on $\aPull$ is naturally isomorphic to the identity because
the $\aFin$-completion of an object concentrated over $\bT$ is
trivial. 
\end{proof}

\begin{rem}
The observations above (and the fact that limits in $\Sp^{\bT}[\oE]$
are created in $\Sp^{\bT}$) show that the $(\infty,1)$-category
$\Sp^{\bT}[\oE]$ of $\oE$-algebras is the recollement (in the sense
of~\cite[A.8.1]{Lurie-HA}) of the subcategory of $\oE$-algebras
concentrated over $\bT$ and the subcategory of $\aFin$-complete
$\oE$-algebras.
\end{rem}

To complete the proof of Theorem~\ref{main:mult}, it now suffices to
show that the categorical $\bT$-fixed point functor from
$\Sp^{\bT}[\oE]/\bT$ to $\Sp[\oE^{\bT}]$ is an
equivalence.  This is again a consequence of the theory
of~\cite{BM-push} in the positive dimensional case; the analogous
result does not hold for finite groups.  We break this argument into
two parts, first extracting the part special to the positive
dimensional case.  We write $j\colon \oE^{\bT}\to \oE$ for the
inclusion of the fixed point operad and 
\[
\begin{tikzcd}
\Sp^{\bT}[\oE^{\bT}] \arrow[r, shift left=.5ex, "j_{*}"]
&\Sp^{\bT}[\oE] \arrow[l, shift left=.5ex, "j^{*}"]
\end{tikzcd}
\]
to denote the pushforward/forgetful adjunction for change of operad
along $j$.

\begin{prop}\label{prop:jpush}
The operadic pushforward $j_{*}$ restricts to an
equivalence\break $\Sp^{\bT}[\oE^{\bT}]/\bT\to \Sp^{\bT}[\oE]/\bT$.
\end{prop}

\begin{proof}
The calculation~\cite[1.3]{BM-push} for the geometric fixed points
$\Phi^{C}$ for $C\in \aFin$ shows that when $X$ is concentrated over
$\bT$ so is $j_{*}X$. The calculation~\cite[4.1]{BM-push} for the
geometric fixed points $\Phi^{\bT}$ shows that $j_{*}$ does not change
$\Phi^{\bT}$ and the unit and counit of the adjunction are inverse
isomorphisms in these $(\infty,1)$-categories.
\end{proof}

The following proposition is more general, and its analogue holds for
any finite group or compact Lie group; it is the multiplicative
refinement of~\cite[II.9.6]{LMS}. In the statement
\[
\epsilon_{*}\colon \Sp[\oE^{\bT}]\to \Sp^{\bT}[\oE^{\bT}]
\]
denotes the left adjoint to the categorical fixed point functor
\[
\Sp^{\bT}[\oE^{\bT}]\to \Sp[\oE^{\bT}].
\]

\begin{prop}\label{prop:fpequiv}
The categorical $\bT$-fixed point functor 
\[
(-)^{\bT}\colon \Sp^{\bT}[\oE^{\bT}]/\bT\to \Sp[\oE^{\bT}]
\]
is an equivalence with inverse the functor $Z\mapsto \epsilon_{*}Z\sma
j^{*}\tEFinE$.
\end{prop}

\begin{proof}
The adjunctions for $\epsilon_{*}$ and $(-)\sma j^{*}\tEFinE$ induce
natural transformations relating the identity functors and the
composite functors; forgetting multiplicative structure (forgetting to
the $(\infty,1)$-categories $\Sp^{\bT}/\bT$ and $\Sp$), these become
natural isomorphisms by~\cite[II.9.6]{LMS}. 
\end{proof}

Combining Theorem~\ref{thm:concvers} with
Propositions~\ref{prop:jpush} and~\ref{prop:fpequiv} proves
Theorem~\ref{main:mult} since 
the composite functor
\[
\Sp^{\bT}_{\aFin}[\oE]\to \Sp^{\bT}[\oE]/\bT\overto{\sim} 
\Sp[\oE^{\bT}]
\]
in these results is 
\[
Y\mapsto Y^{E\aFin}\sma \tEFinE \mapsto
(Y^{E\aFin}\sma \tEFinE)^{\bT}\iso
\Phi^{\bT}(Y^{E\aFin})=T^{\bT}_{\aFin}(Y).
\]



\bibliographystyle{plain}
\bibliography{bluman}

\ifx\nolinkurl\undefined\def\nolinkurl#1{\texttt{\chardef~126\relax #1}}\fi
\begin{thebibliography}{10}

\bibitem{AbramKriz-Cobordism}
William~C. Abram and Igor Kriz.
\newblock The equivariant complex cobordism ring of a finite abelian group.
\newblock {\em Math. Res. Lett.}, 22(6):1573--1588, 2015.

\bibitem{ABGHLM}
Vigleik Angeltveit, Andrew~J. Blumberg, Teena Gerhardt, Michael~A. Hill, Tyler
  Lawson, and Michael~A. Mandell.
\newblock Topological cyclic homology via the norm.
\newblock {\em Doc. Math.}, 23:2101--2163, 2018.

\bibitem{AyalaMazelGeeRozenblyum-Stratified}
David Ayala, Aaron Mazel-Gee, and Nick Rozenblyum.
\newblock Stratified noncommutative geometry.
\newblock {\em Mem. Amer. Math. Soc.}, 297(1485):iii+260, 2024.

\bibitem{Barwick-Mackey}
Clark Barwick.
\newblock Spectral {M}ackey functors and equivariant algebraic {$K$}-theory
  ({I}).
\newblock {\em Adv. Math.}, 304:646--727, 2017.

\bibitem{BHM-Norms}
Andrew~J. Blumberg, Michael~A. Hill, and Michael~A. Mandell.
\newblock Norms for compact {L}ie groups in equivariant stable homotopy theory.
\newblock Preprint, arXiv:2212.11404, 2022.

\bibitem{BM-cycl23}
Andrew~J. Blumberg and Michael~A. Mandell.
\newblock The homotopy theory of cyclotomic spectra, 10 years later.
\newblock Preprint, arXiv:2412.15928, 2024.

\bibitem{BM-tthh}
Andrew~J. Blumberg and Michael~A. Mandell.
\newblock The strong {K}\"unneth theorem for topological periodic cyclic
  homology.
\newblock {\em Mem. Amer. Math. Soc.}, 301(1508):v+102, 2024.

\bibitem{BM-push}
Andrew~J. Blumberg and Michael~A. Mandell.
\newblock A multiplicative version of the {tom Dieck} splitting.
\newblock {\em Trans.\ Amer.\ Math.\ Soc.}, 2026.
\newblock To appear.

\bibitem{ChadwickMandell}
Steven~Greg Chadwick and Michael~A. Mandell.
\newblock {$E_n$} genera.
\newblock {\em Geom. Topol.}, 19(6):3193--3232, 2015.

\bibitem{Elmendorf-Systems}
A.~D. Elmendorf.
\newblock Systems of fixed point sets.
\newblock {\em Trans. Amer. Math. Soc.}, 277(1):275--284, 1983.

\bibitem{EKMM}
A.~D. Elmendorf, I.~Kriz, M.~A. Mandell, and J.~P. May.
\newblock {\em Rings, modules, and algebras in stable homotopy theory},
  volume~47 of {\em Mathematical Surveys and Monographs}.
\newblock American Mathematical Society, Providence, RI, 1997.
\newblock With an appendix by M. Cole.

\bibitem{Glasman-Stratified}
Saul Glasman.
\newblock Stratified categories, geometric fixed points and a generalized
  {A}rone-{C}hing theorem.
\newblock Preprint, arXiv:1507.01976, 2015.

\bibitem{GreenleesMay-Tate}
J.~P.~C. Greenlees and J.~P. May.
\newblock Generalized {T}ate cohomology.
\newblock {\em Mem. Amer. Math. Soc.}, 113(543):viii+178, 1995.

\bibitem{GuillouMay-Presheaves}
Bertrand~J. Guillou and J.~Peter May.
\newblock Models of {$G$}-spectra as presheaves of spectra.
\newblock {\em Algebr. Geom. Topol.}, 24(3):1225--1275, 2024.

\bibitem{HillHopkins-EqSymMon}
Michael~A. Hill and Michael~J. Hopkins.
\newblock Equivariant symmetric monoidal structures.
\newblock Preprint arXiv:1610.03114, 2016.

\bibitem{LMS}
L.~G. Lewis, Jr., J.~P. May, M.~Steinberger, and J.~E. McClure.
\newblock {\em Equivariant stable homotopy theory}, volume 1213 of {\em Lecture
  Notes in Mathematics}.
\newblock Springer-Verlag, Berlin, 1986.

\bibitem{LiPan-Normed}
Zhenpeng Li and Kailin Pan.
\newblock Normed equivariant ring spectra and {$\mathbb{A}_n$}-modules.
\newblock In preparation.

\bibitem{Lurie-HA}
J.~Lurie.
\newblock Higher algebra.
\newblock Preprint. Available at
  \nolinkurl{http://www.math.harvard.edu/~lurie/HA.pdf}, 2017.

\bibitem{Mandell-Operads}
Michael~A. Mandell.
\newblock Operads and operadic algebras in homotopy theory.
\newblock In {\em Stable categories and structured ring spectra}, volume~69 of
  {\em Math. Sci. Res. Inst. Publ.}, pages 183--247. Cambridge Univ. Press,
  Cambridge, 2022.

\bibitem{May-Alaska}
J.~P. May.
\newblock {\em Equivariant homotopy and cohomology theory}, volume~91 of {\em
  CBMS Regional Conference Series in Mathematics}.
\newblock Published for the Conference Board of the Mathematical Sciences,
  Washington, DC, 1996.
\newblock With contributions by M. Cole, G. Comeza{\~n}a, S. Costenoble, A. D.
  Elmendorf, J. P. C. Greenlees, L. G. Lewis, Jr., R. J. Piacenza, G.
  Triantafillou, and S. Waner.

\bibitem{McClure-EinftyTate}
J.~E. McClure.
\newblock {$E_\infty$}-ring structures for {T}ate spectra.
\newblock {\em Proc. Amer. Math. Soc.}, 124(6):1917--1922, 1996.

\bibitem{NikolausScholze}
Thomas Nikolaus and Peter Scholze.
\newblock On topological cyclic homology.
\newblock {\em Acta Math.}, 221(2):203--409, 2018.

\bibitem{Yang-Normed}
Lucy Yang.
\newblock On normed {$\mathbb{E}_{\infty}$}-rings in genuine equivariant
  {$C_p$}-spectra.
\newblock {\em International Mathematics Research Notices}, 2025(3):rnae262,
  February 2025.

\end{thebibliography}

\end{document}